\documentclass[11pt]{article}
\usepackage[margin=1.1in]{geometry}
\usepackage{amsmath,amssymb,amsthm}
\usepackage{mathtools}
\usepackage{enumitem}
\usepackage{booktabs}
\usepackage{tikz}
\usepackage[hidelinks]{hyperref}

\newtheorem{theorem}{Theorem}[section]
\newtheorem{lemma}[theorem]{Lemma}
\newtheorem{proposition}[theorem]{Proposition}
\newtheorem{corollary}[theorem]{Corollary}
\newtheorem{question}[theorem]{Question}
\theoremstyle{definition}
\newtheorem{definition}[theorem]{Definition}
\theoremstyle{remark}
\newtheorem{remark}[theorem]{Remark}
\numberwithin{equation}{section}

\newcommand{\Q}{\mathbb{Q}}
\newcommand{\R}{\mathbb{R}}
\newcommand{\Z}{\mathbb{Z}}
\newcommand{\one}{\mathbf{1}}
\newcommand{\tr}{\mathsf{T}}
\newcommand{\cT}{\mathcal{T}}
\newcommand{\degQ}{\deg_{\Q}}
\DeclareMathOperator{\adj}{adj}
\DeclareMathOperator{\diag}{diag}

\begin{document}

\title{Single forbidden mixed graphs whose Tur\'an density coefficients have prescribed algebraic degree}

\author{Junjie Wang$^{a}$, Yaoping Hou$^{a,}$\thanks{\hangindent=1.8em\hangafter=1 Corresponding author.\\ \textit{E-mail address:} yphou@hunnu.edu.cn}\\[2mm]
$^{a}$College of Mathematics and Statistics, Hunan Normal University,\\
Changsha, Hunan, 410081, China}

\date{}

\maketitle

\begin{abstract}
	A \emph{mixed graph} is obtained from a graph by replacing some of its edges by arcs, that is, directed edges. The \emph{Tur\'an density coefficient} $\theta(F)$ of a mixed graph $F$, introduced by Mani and Yu [J. Combin. Theory Ser.~B 167 (2024) 119--163], is the supremum of all $\rho\ge1$ such that every $F$-free mixed graph on $n$ vertices has total weight at most $(1+o(1))\binom n2$, where edges have weight $1$ and arcs have weight $\rho$. Mani and Yu proved that $\theta(F)$ is algebraic whenever it is finite, and that every positive integer is the algebraic degree of the coefficient of some finite family of mixed graphs. They asked whether a single forbidden mixed graph suffices. We answer this question in the affirmative.  We also show that the number fields generated by the finite coefficients of single mixed graphs are exactly the totally real number fields contained in $\R$, and that the golden ratio is the coefficient of a finite family of mixed graphs, but not of a single mixed graph.
	
	\medskip
	\noindent\textbf{Keywords:} Tur\'an problem; mixed graph; Tur\'an density coefficient; spectral radius; algebraic degree
	
	\smallskip
	\noindent\textbf{AMS Classification:} 05C35; 05C20; 05C50
\end{abstract}

\section{Introduction}\label{sec:intro}

Let $F$ be a graph with at least one edge, and let $\mathrm{ex}(n,F)$ be the maximum number of edges of a graph on $n$ vertices that does not contain $F$ as a subgraph. By the Erd\H{o}s--Stone--Simonovits theorem~\cite{ES66,ES46}, which extends Tur\'an's theorem~\cite{Turan}, the \emph{Tur\'an density} $\lim_{n\to\infty}\mathrm{ex}(n,F)/\binom n2$ of $F$ equals $1-1/(\chi(F)-1)$. In particular, Tur\'an densities of graphs are rational. Tur\'an densities of hypergraphs and of families of hypergraphs are defined analogously, but the situation is very different. Finite families of hypergraphs can have irrational Tur\'an densities~\cite{BT,Pikhurko}, and these densities can have arbitrarily large algebraic degree~\cite{LP}, which answers a question of Grosu~\cite{Grosu}. Here the \emph{algebraic degree} of an algebraic number $\alpha$ is the degree $[\Q(\alpha):\Q]$ of its minimal polynomial over $\Q$. Baber and Talbot~\cite{BT} asked whether a single hypergraph can have an irrational Tur\'an density; such hypergraphs were later found by Yan and Peng~\cite{YP} and by Wu~\cite{Wu}. Only recently, Ai, Ding, Liu and Yang~\cite{ADLY} showed that the Tur\'an density of a single hypergraph can have arbitrarily large algebraic degree, and Xiao and Yang~\cite{XY} showed that every number field contained in $\R$ is generated by the Tur\'an density of a single hypergraph; here a \emph{number field} is a finite extension of $\Q$. This suggests that such questions are usually harder for a single forbidden hypergraph than for finite families.

Mani and Yu~\cite{MY} introduced a Tur\'an problem for \emph{mixed graphs}, in which two vertices may be joined by an undirected edge or by an arc, that is, a directed edge; Tur\'an problems for directed graphs were studied by Brown and Harary~\cite{BrHa} and by Brown, Erd\H{o}s and Simonovits~\cite{BES}. A mixed graph $F$ is contained in a mixed graph $G$ if $F$ can be obtained from $G$ by deleting vertices, deleting edges and arcs, and replacing arcs by edges; otherwise $G$ is $F$-free. We stress that this differs from the usual notion of a subgraph: an edge of $F$ may be realized by an arc of $G$. For $\rho\ge 1$, assign weight $1$ to each edge and weight $\rho$ to each arc. The \emph{Tur\'an density coefficient} $\theta(F)$ is the supremum of all $\rho\ge1$ such that every $F$-free mixed graph on $n$ vertices has total weight at most $(1+o(1))\binom n2$; see Definition~\ref{def:theta} for the precise definition. If $F$ has an arc, then the complete graph $K_n$, viewed as a mixed graph without arcs, is $F$-free and has total weight $\binom n2$. Thus $\theta(F)$ measures how large the weight of an arc can be while $K_n$ remains asymptotically optimal. For example, if $F$ is a triangle with one arc and two edges, then $\theta(F)=2$ by~\cite{MY}. The Tur\'an density coefficient of a family of mixed graphs is defined in the same way, except that every member of the family is forbidden.

Mani and Yu proved an analogue of the Erd\H{o}s--Stone--Simonovits theorem and a variational characterization of $\theta(F)$, which expresses $\theta(F)$ as the minimum of finitely many optimization problems (see Theorem~\ref{thm:MY}). They showed that $\theta(F)$ can be irrational but is algebraic whenever it is finite, and that every positive integer is the algebraic degree of the Tur\'an density coefficient of some finite family of forbidden mixed graphs. They asked the following question.

\begin{question}[Mani and Yu~\cite{MY}]\label{q:MY}
	Is it true that for every positive integer $d$ there is a mixed graph $F$ such that $\theta(F)$ has algebraic degree $d$?
\end{question}

In this paper we answer Question~\ref{q:MY} in the affirmative. We use $\degQ(\alpha)$ to denote the algebraic degree of an algebraic number $\alpha$. For a graph $S$, let $\lambda_1(S)$ denote the largest eigenvalue of its adjacency matrix; since this matrix is nonnegative, $\lambda_1(S)$ is also its spectral radius. For a mixed graph $F$, connectedness, independent sets and the chromatic number $\chi(F)$ refer to the graph obtained from $F$ by replacing every arc by an edge.

\begin{theorem}\label{thm:main}
	For every positive integer $d$ there is a connected mixed graph $F$ with $1<\theta(F)<\infty$ and $\degQ(\theta(F))=d$. Moreover, for each $d$ there are connected mixed graphs $F_1,F_2,\dots$ such that the numbers $\theta(F_n)$ have algebraic degree $d$, are strictly decreasing, and converge to $1$.
\end{theorem}

The mixed graph $F$ is constructed explicitly in Section~\ref{sec:construction}. Theorem~\ref{thm:main} is derived from the following result together with an algebraic construction.

\begin{theorem}\label{thm:realization}
	Let $S$ be a graph of order $r\ge 3$ with
	\begin{equation}\label{eq:window}
		r-2<\lambda_1(S)<r-1 .
	\end{equation}
	Then there is a connected mixed graph $F$ with $\chi(F)=r$ and $\theta(F)=1+1/\lambda_1(S)$. Moreover, $F$ can be chosen so that
	\[
	|V(F)|\le 3\,r^{3^{\binom r2}}(r+1)^{3^{\binom{r+1}2}} .
	\]
\end{theorem}

Since $\lambda_1(K_n)=n-1$, condition~\eqref{eq:window} says that $\lambda_1(S)$ lies strictly between $\lambda_1(K_{r-1})$ and $\lambda_1(K_r)$; the upper bound only excludes $S=K_r$. To apply Theorem~\ref{thm:realization}, we need graphs satisfying~\eqref{eq:window} whose spectral radius has a prescribed algebraic degree. For positive integers $k$ and $s$, we choose $S$ to be the complete graph of order $2k+s$ with the edges of a path on $2k$ vertices removed, and determine all pairs $(k,s)$ for which $\lambda_1(S)$ has algebraic degree $k+1$ (Theorem~\ref{thm:irreducible}); for example, this holds for $s=2k$, and then $S$ also satisfies~\eqref{eq:window}. For $d\ge2$, the mixed graph $F$ in Theorem~\ref{thm:main} can be chosen so that $\chi(F)=r_d$, where $r_d=4(d-1)$, and
\begin{equation}\label{eq:orderbound}
|V(F)|\le 3\, r_d^{\,3^{\binom{r_d}{2}}}\,(r_d+1)^{3^{\binom{r_d+1}{2}}} .
\end{equation}
The chromatic number $4(d-1)$ is best possible up to a constant factor, since every mixed graph $F$ with at least one arc, $1<\theta(F)<\infty$ and $\degQ(\theta(F))=d$ satisfies $\chi(F)\ge d-1$ by Corollary~\ref{cor:degree}.

Theorem~\ref{thm:realization} also allows us to determine which number fields are generated by the Tur\'an density coefficients of single mixed graphs. A number field is \emph{totally real} if all its embeddings into the complex numbers have their images in $\R$.

\begin{theorem}\label{thm:fields}
	Let $K\subseteq\R$ be a number field. There is a connected mixed graph $F$ with at least one arc such that $1<\theta(F)<\infty$ and $\Q(\theta(F))=K$ if and only if $K$ is totally real. Moreover, if $K$ is totally real, then $\theta(F)$ can be chosen arbitrarily close to $1$.
\end{theorem}

In contrast, as mentioned above, every number field contained in $\R$ is generated by the Tur\'an density of a single hypergraph~\cite{XY}. Theorem~\ref{thm:fields} implies Theorem~\ref{thm:main}, because there are totally real number fields of every degree $d$: by Dirichlet's theorem there is a prime $p\equiv1\pmod{2d}$, and then $\Q(\cos(2\pi/p))$ has a subfield of degree $d$. The direct proof of Theorem~\ref{thm:main} in Section~\ref{sec:degree} uses much smaller graphs~$S$. We also show that the Tur\'an density coefficient of a finite family is not always attained by a single mixed graph: the golden ratio $(1+\sqrt5)/2$ is the Tur\'an density coefficient of a finite family of mixed graphs, but not of a single mixed graph (Proposition~\ref{prop:golden}).

Let us briefly describe the proof of Theorem~\ref{thm:realization}. We need three notions, which are defined precisely in Section~\ref{sec:prelim}. A mixed graph is complete if any two of its vertices are joined by an edge or an arc. A blow-up of a mixed graph is obtained by replacing each vertex by an independent set. A homomorphism of mixed graphs maps every arc to an arc with the same direction, and every edge to an edge or an arc. Mani and Yu showed that if $F$ has an arc and $1<\theta(F)<\infty$, then $\theta(F)$ is determined by finitely many complete mixed graphs whose blow-ups are $F$-free. In Section~\ref{sec:prelim} we restate their variational characterization in terms of the spectral radius of the graph formed by the arcs of a complete mixed graph; a larger spectral radius forces a smaller value of $\theta(F)$. All blow-ups of a complete mixed graph $T$ are $F$-free if and only if $F$ has no homomorphism to $T$ (Lemma~\ref{lem:admissible}). We therefore need a single mixed graph $F$ that admits a homomorphism to every complete mixed graph that would force $\theta(F)<1+1/\lambda_1(S)$, but admits no homomorphism to a complete mixed graph constructed from $S$. The first requirement is met by a construction based on the direct product of all such complete mixed graphs with at most $r+1$ vertices, in which two tuples of vertices are adjacent if and only if they are adjacent in every coordinate. Products of hypergraphs were recently used by Xiao and Yang~\cite{XY} to pass from a finite family of forbidden hypergraphs to a single forbidden hypergraph. However, a product alone does not guarantee the second requirement, which is the main difficulty. We overcome it using the following known fact~\cite{Borg,GL}: given complete graphs with at least three vertices each, every proper coloring of their direct product with the minimum number of colors is induced by the projection onto one of these complete graphs (Lemma~\ref{lem:rigidity}).

The rest of this paper is organized as follows. In Section~\ref{sec:prelim} we introduce notation and recall the results of Mani and Yu. In Section~\ref{sec:realization} we prove Theorem~\ref{thm:realization}. In Section~\ref{sec:degree} we study the graphs obtained from complete graphs by deleting the edges of a path and prove Theorem~\ref{thm:main}. In Section~\ref{sec:accumulation} we prove Theorem~\ref{thm:fields} and further results on the set of all Tur\'an density coefficients. We conclude with an open problem in Section~\ref{sec:remarks}.

\section{Preliminaries}\label{sec:prelim}

\subsection{Mixed graphs and homomorphisms}

For a positive integer $m$, let $[m]=\{1,\dots,m\}$. For a graph $G$, let $A(G)$ denote its adjacency matrix. We use $\one$ to denote the all-ones vector, $e_i$ to denote the standard basis vector indexed by $i$, and $I$ and $J$ to denote the identity matrix and the all-ones matrix, respectively; their orders will be clear from the context.

All mixed graphs in this paper are finite and loopless. Any two distinct vertices are joined by at most one of the following: an (undirected) \emph{edge}, or an \emph{arc} in one of the two directions. In particular, no two vertices are joined by arcs in both directions. We use $uv$ to denote an edge and $u\to v$ to denote an arc with \emph{tail} $u$ and \emph{head} $v$. Two vertices are \emph{adjacent} if they are joined by an edge or an arc. Let $e_u(G)$ and $e_d(G)$ denote the numbers of edges and arcs of $G$, respectively. The \emph{underlying graph} of $G$ is the graph obtained from $G$ by replacing every arc by an edge. Notions such as connectivity, independent sets, bipartiteness and the chromatic number $\chi(G)$ refer to the underlying graph.

A mixed graph $F$ is \emph{contained} in $G$, denoted by $F\subseteq G$, if $F$ can be obtained from $G$ by deleting vertices, deleting edges and arcs, and replacing arcs by edges. Equivalently, there is an injection $\varphi\colon V(F)\to V(G)$ that maps every edge $uv$ of $F$ to an edge or an arc between $\varphi(u)$ and $\varphi(v)$, and every arc $u\to v$ of $F$ to the arc $\varphi(u)\to\varphi(v)$. In particular, an arc of $F$ can only be realized by an arc of $G$ with the same direction. A mixed graph is \emph{$F$-free} if it does not contain $F$.

\begin{definition}\label{def:theta}
For $n\ge 2$ and $\rho\ge 1$, let
\[
M_F(n,\rho)=\max\left\{\frac{e_u(G)+\rho\,e_d(G)}{\binom n2}\colon |V(G)|=n,\ F\not\subseteq G\right\},
\]
and define the \emph{Tur\'an density coefficient} of $F$ by
\[
\theta(F)=\sup\Bigl\{\rho\ge 1\colon \limsup_{n\to\infty}M_F(n,\rho)\le 1\Bigr\}.
\]
The value $\infty$ is allowed.
\end{definition}

Unless stated otherwise, forbidden mixed graphs have at least one arc. Since $e_u(G)+e_d(G)\le\binom n2$ for every mixed graph $G$ of order $n$, and $M_F(n,\rho)$ is nondecreasing in $\rho$, the set in the definition of $\theta(F)$ is an interval containing $1$. The condition $\limsup_n M_F(n,\rho)\le 1$ means that $e_u(G)+\rho\,e_d(G)\le\binom n2+o(n^2)$ for all $F$-free mixed graphs $G$ of order $n$. 

A \emph{homomorphism} from a mixed graph $F$ to a mixed graph $T$ is a map $f\colon V(F)\to V(T)$ such that every arc $u\to v$ of $F$ is mapped to the arc $f(u)\to f(v)$ of $T$, and for every edge $uv$ of $F$, the vertices $f(u)$ and $f(v)$ are adjacent in $T$. Since $T$ is loopless, adjacent vertices of $F$ have distinct images, whereas nonadjacent vertices may have the same image. We use $F\to T$ to denote that such a map exists, and $F\not\to T$ otherwise.

A mixed graph is \emph{complete} if any two distinct vertices are adjacent. Let $T$ be a complete mixed graph on $[m]$ and let $n_1,\dots,n_m\ge 0$ be integers. The \emph{blow-up} $T(n_1,\dots,n_m)$ is obtained by replacing each vertex $i$ by an independent set $V_i$ of size $n_i$, and joining every vertex of $V_i$ to every vertex of $V_j$ by an edge if $ij$ is an edge of $T$, and by an arc from $V_i$ to $V_j$ if $i\to j$ is an arc of $T$. Empty parts are allowed.

\begin{lemma}\label{lem:admissible}
Every blow-up of a complete mixed graph $T$ is $F$-free if and only if $F\not\to T$.
\end{lemma}

\begin{proof}
Let $V(T)=[m]$. Suppose first that $F$ is contained in a blow-up $T(n_1,\dots,n_m)$, let $\varphi$ be an injection as in the definition of containment, and let $p$ map every vertex of $V_i$ to $i$. Since every part $V_i$ is independent, every edge or arc of the blow-up joins two different parts $V_i$ and $V_j$; it is an edge if $ij$ is an edge of $T$, and an arc from $V_i$ to $V_j$ if $i\to j$ is an arc of $T$. Hence, if $u\to v$ is an arc of $F$, then $\varphi(u)\to\varphi(v)$ is an arc of the blow-up, so $p(\varphi(u))\to p(\varphi(v))$ is an arc of $T$. If $uv$ is an edge of $F$, then $\varphi(u)$ and $\varphi(v)$ are adjacent in the blow-up, so $p(\varphi(u))$ and $p(\varphi(v))$ are adjacent in $T$. Thus $p\circ\varphi$ is a homomorphism from $F$ to $T$.

Conversely, let $f$ be a homomorphism from $F$ to $T$, and let $N=|V(F)|$. Since $|f^{-1}(i)|\le N$ for every $i\in[m]$, there is an injection $\varphi$ from $V(F)$ to the vertex set of $T(N,\dots,N)$ such that $\varphi(u)\in V_{f(u)}$ for every $u\in V(F)$. If $u\to v$ is an arc of $F$, then $f(u)\to f(v)$ is an arc of $T$, so $\varphi(u)\to\varphi(v)$ is an arc of $T(N,\dots,N)$. If $uv$ is an edge of $F$, then $f(u)$ and $f(v)$ are adjacent in $T$, so $\varphi(u)$ and $\varphi(v)$ are adjacent in $T(N,\dots,N)$. Hence $F\subseteq T(N,\dots,N)$.
\end{proof}

We call a complete mixed graph $T$ \emph{$F$-admissible} if the equivalent conditions of Lemma~\ref{lem:admissible} hold.

\subsection{A variational characterization}

We now recall the results of Mani and Yu that we need. Let $V_{\mathrm{t}}(F)$ be the set of tails of arcs of $F$, and let $V_{\mathrm{h}}(F)$ be the set of heads. Following~\cite{MY}, we say that $F$ is \emph{collapsible} if both $V_{\mathrm{t}}(F)$ and $V_{\mathrm{h}}(F)$ are independent sets.

If $F$ is collapsible and has an arc, then $V_{\mathrm{t}}(F)\cap V_{\mathrm{h}}(F)=\emptyset$. Indeed, if $v$ were both a tail and a head, then for any arc $u\to v$ the vertices $u$ and $v$ would be adjacent and both lie in the independent set $V_{\mathrm{t}}(F)$, a contradiction. Hence every arc is directed from $V_{\mathrm{t}}(F)$ to $V_{\mathrm{h}}(F)$.

For such $F$, let $F^{\triangleright}$ be the \emph{head-tail collapsing} of $F$~\cite{MY}, obtained from $F$ by identifying all vertices of $V_{\mathrm{t}}(F)$ into a single vertex $a$ and all vertices of $V_{\mathrm{h}}(F)$ into a single vertex $b$, leaving all other vertices unchanged. Multiple adjacencies are merged, and $a$ and $b$ are joined by the arc $a\to b$; an edge between $a$ and $b$ would be redundant, since an edge can be realized by an arc. No loops arise, because the identified sets are independent. Let
\begin{equation}\label{eq:qF}
q(F)=\chi(F^{\triangleright})-1\le\chi(F)+1 .
\end{equation}
The inequality holds because a proper coloring of $F$ restricted to $V(F)\setminus(V_{\mathrm{t}}(F)\cup V_{\mathrm{h}}(F))$, together with two new colors for $a$ and $b$, is a proper coloring of $F^{\triangleright}$; hence $\chi(F^{\triangleright})\le\chi(F)+2$.

We need the following consequences of the results in~\cite{MY}.

\begin{theorem}[\cite{MY}]\label{thm:MYfacts}
Let $F$ be a mixed graph with at least one arc.
\begin{enumerate}[label=\textup{(\roman*)}, ref=\textup{(\roman*)}]
\item\label{MY:collapsible} If $1<\theta(F)<\infty$, then $F$ is collapsible.
\item\label{MY:interval} If $F$ is collapsible and not bipartite, then $1<\theta(F)<\infty$.
\item\label{MY:upper} If $1<\theta(F)<\infty$ and $\chi(F)\ge 3$, then $\theta(F)\le 1+1/(\chi(F)-2)$.
\item\label{MY:onearc} If $F$ has exactly one arc and $\chi(F)\ge 3$, then $\theta(F)=1+1/(\chi(F)-2)$.
\end{enumerate}
\end{theorem}

If $1<\theta(F)<\infty$, then $F$ is collapsible by Theorem~\ref{thm:MYfacts}\ref{MY:collapsible}, so $q(F)$ is defined, and $\theta(F)$ is given by a variational formula. The following theorem is a restatement of the variational characterization of Mani and Yu~\cite{MY} in our notation.

\begin{theorem}[\cite{MY}]\label{thm:MY}
Let $F$ be a mixed graph with at least one arc and $1<\theta(F)<\infty$. Let $\cT_F$ be the set of $F$-admissible complete mixed graphs, up to isomorphism, that have at least one arc and at most $q(F)$ vertices. For $T\in\cT_F$, let $U_T$ be the adjacency matrix of the graph formed by the edges of $T$, and let $A_T$ be the adjacency matrix of the graph formed by the arcs of $T$, with directions ignored. Then $\cT_F$ is finite and nonempty, and
\begin{equation}\label{eq:variational}
\theta(F)=\min_{T\in\cT_F}\ \min_{\substack{x\ge 0,\ \one^{\tr}x=1\\ x^{\tr}A_Tx>0}}\frac{1-x^{\tr}U_Tx}{x^{\tr}A_Tx}.
\end{equation}
\end{theorem}

In~\cite{MY} the arcs are represented by a matrix with entry $2$ in the position of each arc and $0$ in the reverse position. Its symmetric part is exactly $A_T$, so its quadratic form equals $x^{\tr}A_Tx$, and~\eqref{eq:variational} agrees with the formula in~\cite{MY}. Moreover, the corresponding condition in~\cite{MY} only involves blow-ups with parts of equal size; this gives the same notion of admissibility, since every blow-up of $T$ is contained in one with parts of equal size. The bound $q(F)$ on the number of vertices is no restriction. Indeed, if a complete mixed graph $T$ has an arc and more than $q(F)$ vertices, then the color classes of a proper coloring of $F^{\triangleright}$ with $q(F)+1$ colors can be mapped to distinct vertices of $T$ so that $a\to b$ is mapped to an arc of $T$, and hence $F\to T$.

For a complete mixed graph $T$, let $D(T)$ be the graph on $V(T)$ in which two vertices are adjacent if and only if they are joined by an arc in $T$; we call $D(T)$ the \emph{directed support} of $T$. Thus $A_T=A(D(T))$ is the adjacency matrix of the graph $D(T)$. In particular, the directions of the arcs of $T$ do not appear in~\eqref{eq:variational}; they affect only whether $T$ is $F$-admissible.

\begin{proposition}\label{prop:spectral}
Under the hypotheses of Theorem~\ref{thm:MY}, let $L(F)=\max_{T\in\cT_F}\lambda_1(D(T))$. Then
\begin{equation}\label{eq:spectral}
\theta(F)=1+\frac{1}{L(F)} .
\end{equation}
The maximum defining $L(F)$ is attained by a complete mixed graph of order at most $q(F)\le\chi(F)+1$.
\end{proposition}

\begin{proof}
Let $T\in\cT_F$. Since $T$ is complete and loopless, $U_T+A_T=J-I$. Since $T$ has an arc, $\lambda_1(D(T))>0$. Let $x\ge0$ satisfy $\one^{\tr}x=1$ and $x^{\tr}A_Tx>0$. Then $x^{\tr}Jx=(\one^{\tr}x)^2=1$, and hence
\[
1-x^{\tr}U_Tx=x^{\tr}Jx-x^{\tr}(J-I-A_T)x=x^{\tr}x+x^{\tr}A_Tx .
\]
By the Rayleigh principle, $x^{\tr}A_Tx\le\lambda_1(D(T))\,x^{\tr}x$, and therefore
\[
\frac{1-x^{\tr}U_Tx}{x^{\tr}A_Tx}=1+\frac{x^{\tr}x}{x^{\tr}A_Tx}\ge1+\frac{1}{\lambda_1(D(T))}.
\]
Equality holds if $x$ is a nonnegative eigenvector of $A_T$ for $\lambda_1(D(T))$ with $\one^{\tr}x=1$, since then $x^{\tr}A_Tx=\lambda_1(D(T))\,x^{\tr}x>0$; such a vector exists for every nonnegative symmetric matrix~\cite{BH}, even if the graph $D(T)$ is disconnected. Hence, for every $T\in\cT_F$,
\[
\min_{\substack{x\ge 0,\ \one^{\tr}x=1\\ x^{\tr}A_Tx>0}}\frac{1-x^{\tr}U_Tx}{x^{\tr}A_Tx}=1+\frac{1}{\lambda_1(D(T))}.
\]
Since $\cT_F$ is finite and nonempty and the function $t\mapsto 1+1/t$ is decreasing on $(0,\infty)$, it follows from~\eqref{eq:variational} that
\[
\theta(F)=\min_{T\in\cT_F}\Bigl(1+\frac{1}{\lambda_1(D(T))}\Bigr)=1+\frac{1}{\max_{T\in\cT_F}\lambda_1(D(T))}=1+\frac{1}{L(F)}.
\]
This proves~\eqref{eq:spectral}. The last assertion holds because $\cT_F$ is finite and every member of $\cT_F$ has at most $q(F)$ vertices, and $q(F)\le\chi(F)+1$ by~\eqref{eq:qF}.
\end{proof}

\begin{lemma}\label{lem:upper}
If a complete mixed graph $T$ has an arc and $F\not\to T$, then
\[
\theta(F)\le 1+\frac{1}{\lambda_1(D(T))}.
\]
\end{lemma}

\begin{proof}
Let $V(T)=[m]$, and let $x$ be a nonnegative eigenvector of $A_T$ for $\lambda_1(D(T))$ with $\one^{\tr}x=1$. For $n\ge2$, let $n_i=\lfloor x_in\rfloor$ for $2\le i\le m$, let $n_1=n-\sum_{i=2}^m n_i$, and let $G_n=T(n_1,\dots,n_m)$. Then $G_n$ has $n$ vertices, $G_n$ is $F$-free by Lemma~\ref{lem:admissible}, and $|n_i-x_in|<m$ for every $i$. Let $y=(n_1,\dots,n_m)^{\tr}$. Then we have
\begin{align*}
e_u(G_n)&=\tfrac12\,y^{\tr}U_Ty=\tfrac{n^2}{2}\,x^{\tr}U_Tx+O(n),\\
e_d(G_n)&=\tfrac12\,y^{\tr}A_Ty=\tfrac{n^2}{2}\,x^{\tr}A_Tx+O(n).
\end{align*}
Since $\binom n2=\frac{n^2}{2}+O(n)$, $U_T=J-I-A_T$, $x^{\tr}Jx=1$ and $x^{\tr}A_Tx=\lambda_1(D(T))\,x^{\tr}x$, it follows that
\begin{align*}
\lim_{n\to\infty}\frac{e_u(G_n)+\rho\,e_d(G_n)}{\binom n2}
&=x^{\tr}U_Tx+\rho\,x^{\tr}A_Tx=1-x^{\tr}x+(\rho-1)\,x^{\tr}A_Tx\\
&=1+\bigl((\rho-1)\lambda_1(D(T))-1\bigr)\,x^{\tr}x .
\end{align*}
If $\rho>1+1/\lambda_1(D(T))$, then $(\rho-1)\lambda_1(D(T))-1>0$ and $x^{\tr}x>0$, so this limit exceeds $1$. Since $G_n$ is $F$-free, $M_F(n,\rho)\ge\bigl(e_u(G_n)+\rho\,e_d(G_n)\bigr)/\binom n2$, so $\limsup_n M_F(n,\rho)>1$. Hence no $\rho>1+1/\lambda_1(D(T))$ belongs to the set in Definition~\ref{def:theta}, and therefore $\theta(F)\le1+1/\lambda_1(D(T))$.
\end{proof}

Lemma~\ref{lem:upper} holds for complete mixed graphs $T$ of any order; we use this in Section~\ref{sec:coefficient}.

\section{Proof of Theorem~\texorpdfstring{\ref{thm:realization}}{1.3}}\label{sec:realization}

In this section we prove Theorem~\ref{thm:realization}. As explained in the introduction, we need a mixed graph $F$ that admits a homomorphism to every complete mixed graph that would force $\theta(F)<1+1/\lambda_1(S)$, but no homomorphism to a complete mixed graph constructed from $S$. The first property will follow from the definition of the direct product, and the second from Lemma~\ref{lem:rigidity}, which we prove first.

\subsection{Colorings of direct products of complete graphs}\label{sec:rigidity}

For integers $r_1,\dots,r_m\ge 2$, the \emph{direct product} $H=K_{r_1}\times\cdots\times K_{r_m}$ has vertex set $[r_1]\times\cdots\times[r_m]$, and two vertices are adjacent if and only if they differ in every coordinate. This product is also called the tensor or categorical product. Let $r=\min_i r_i$. The vertices $(t,\dots,t)$ with $t\in[r]$ form a clique of order $r$, so $\chi(H)\ge r$. On the other hand, if $r_j=r$, then the projection $x\mapsto x_j$ of $H$ onto $K_{r_j}$ is a proper $r$-coloring of $H$. Hence $\chi(H)=r$. The next lemma shows that, when $r\ge3$, these projections are the only proper $r$-colorings of $H$, up to a permutation of the colors. In Section~\ref{sec:coefficient} we apply it to complete graphs of orders $r$ and $r+1$.

When $r_1=\cdots=r_m$, the lemma is due to Greenwell and Lov\'asz~\cite{GL}; see~\cite{ADFS} for a proof via Fourier analysis, and~\cite{Zhang} for independent sets in direct products of vertex-transitive graphs. For arbitrary $r_1,\dots,r_m\ge3$, it also follows from a theorem of Borg~\cite{Borg}, who characterized the largest families of tuples any two of which agree in at least one coordinate; these families are exactly the maximum independent sets of $H$. We include a short elementary proof.

\begin{lemma}\label{lem:rigidity}
Let $H=K_{r_1}\times\cdots\times K_{r_m}$, where $r=\min_i r_i\ge3$. Then for every proper $r$-coloring $f$ of $H$ there are an index $j\in[m]$ with $r_j=r$ and a permutation $\pi$ of $[r]$ such that
\[
f(x_1,\dots,x_m)=\pi(x_j)
\]
for every vertex $(x_1,\dots,x_m)$ of $H$.
\end{lemma}

\begin{proof}
If $m=1$, then $H=K_r$, and every proper $r$-coloring of $H$ is a permutation of $[r]$. Let $m\ge2$. Any two vertices of $H$ can be transformed into each other by changing one coordinate at a time. Since $f$ is not constant, there are therefore two vertices of different colors that differ in exactly one coordinate, say in the $j$th coordinate.

Let $Y=\prod_{i\ne j}[r_i]$. For $c\in[r_j]$ and $y\in Y$, let $(c,y)$ denote the vertex of $H$ whose $j$th coordinate is $c$ and whose other coordinates are given by $y$. We use $y\sim y'$ to denote that $y,y'\in Y$ differ in every coordinate. Thus $(c,y)$ and $(c',y')$ are adjacent in $H$ if and only if $c\ne c'$ and $y\sim y'$. By the choice of $j$, there are distinct $a,b\in[r_j]$ and $u\in Y$ such that the colors $\alpha=f(a,u)$ and $\beta=f(b,u)$ are different. We claim that
\begin{equation}\label{eq:twocolors}
f(a,y)=\alpha\quad\text{and}\quad f(b,y)=\beta\qquad\text{for every }y\in Y .
\end{equation}

First suppose that $y\sim u$. Since $r_i\ge r$ for every $i$, there are $y_3,\dots,y_r\in Y$ such that any two of $u,y,y_3,\dots,y_r$ differ in every coordinate, and there are distinct $c_3,\dots,c_r\in[r_j]\setminus\{a,b\}$. The vertices $(c_3,y_3),\dots,(c_r,y_r)$ are pairwise adjacent, and each of them is adjacent to both $(a,u)$ and $(b,u)$. Hence they have $r-2$ distinct colors, all different from $\alpha$ and $\beta$, so every color in $[r]\setminus\{\alpha,\beta\}$ appears on one of them. The vertex $(a,y)$ is adjacent to all of these vertices and to $(b,u)$, which has color $\beta$; hence $f(a,y)=\alpha$. Similarly, $(b,y)$ is adjacent to all of these vertices and to $(a,u)$, which has color $\alpha$; hence $f(b,y)=\beta$.

Now let $y\in Y$ be arbitrary. Since $r_i\ge3$ for every $i$, there is $y'\in Y$ with $y'\sim u$ and $y'\sim y$. By the previous paragraph, $f(a,y')=\alpha$ and $f(b,y')=\beta$. Applying the previous paragraph again, with $y'$ in place of $u$, we obtain $f(a,y)=\alpha$ and $f(b,y)=\beta$. This proves~\eqref{eq:twocolors}.

Next we show that $f(c,y)=f(c,u)$ for all $c\in[r_j]$ and $y\in Y$. For $c=a$ this is~\eqref{eq:twocolors}. Let $c\ne a$, and choose $y'\in Y$ with $y'\sim u$. The vertices $(c,u)$ and $(a,y')$ are adjacent, and $f(a,y')=\alpha$ by~\eqref{eq:twocolors}, so $f(c,u)\ne\alpha=f(a,u)$. Hence the argument that proves~\eqref{eq:twocolors} also applies with $c$ in place of $b$, and it gives $f(c,y)=f(c,u)$ for every $y\in Y$.

For $c\in[r_j]$, let $\pi(c)=f(c,u)$. We have shown that $f(x_1,\dots,x_m)=\pi(x_j)$ for every vertex $(x_1,\dots,x_m)$ of $H$. If $c,c'\in[r_j]$ are distinct and $y\sim y'$, then $(c,y)$ and $(c',y')$ are adjacent, so $\pi(c)\ne\pi(c')$. Thus $\pi\colon[r_j]\to[r]$ is injective. Since $r_j\ge r$, it follows that $r_j=r$ and that $\pi$ is a permutation of $[r]$.
\end{proof}

\begin{remark}\label{rem:r2}
The assumption $r\ge3$ cannot be omitted. For example, $K_2\times K_2\times K_2$ is a perfect matching on eight vertices. It has $2^4=16$ proper $2$-colorings, but only $6$ of them have the form $x\mapsto\pi(x_j)$.
\end{remark}

\subsection{The construction}\label{sec:construction}

Throughout the rest of this section, let $r\ge3$, let $S$ be a graph on $[r]$, and suppose that $\lambda=\lambda_1(S)$ satisfies $r-2<\lambda<r-1$.

Orient every edge of $S$ arbitrarily, and join every pair of nonadjacent vertices of $S$ by an edge. This gives a complete mixed graph $T_S$ on $[r]$ with $D(T_S)=S$.

Let $T_1,\dots,T_m$ be all labeled complete mixed graphs $T$ on $[r]$ or on $[r+1]$ such that
\begin{equation}\label{eq:competitor}
\lambda_1(D(T))>\lambda ,
\end{equation}
and let $r_i=|V(T_i)|$. Only these two orders are relevant: a graph of order at most $r-1$ has maximum degree, and hence spectral radius, at most $r-2<\lambda$, and we shall see that $q(F)\le r+1$. Since any two distinct vertices of a complete mixed graph are joined in exactly one of three ways (by an edge, or by an arc in one of the two directions), there are $3^{\binom r2}$ labeled complete mixed graphs on $[r]$ and $3^{\binom{r+1}2}$ on $[r+1]$; thus the list is finite. The list contains every tournament on $[r]$, that is, every complete mixed graph on $[r]$ without edges, since its directed support is $K_r$ and $\lambda_1(K_r)=r-1>\lambda$. Hence $\min_i r_i=r$. Moreover, every $T_i$ has an arc, since $\lambda_1(D(T_i))>0$.

Let
\[
X=\prod_{i=1}^m V(T_i)\qquad\text{and}\qquad H=\prod_{i=1}^m K_{r_i},
\]
so that $X$ is the vertex set of the direct product $H$. We use $x\sim_H y$ to denote that $x$ and $y$ differ in every coordinate. Let
\[
C=\{c_x\colon x\in X\},\qquad A=\{a_x\colon x\in X\},\qquad B=\{b_x\colon x\in X\}
\]
be three disjoint copies of $X$, and let $F$ be the mixed graph on $C\cup A\cup B$ defined as follows.
\begin{enumerate}[label=\textup{(\alph*)}, ref=\textup{(\alph*)}]
\item\label{R1} For $x\sim_H y$, the vertices $c_x$ and $c_y$ are joined by an edge.
\item\label{R2} For every ordered pair $(x,y)$ with $x\sim_H y$, both $a_xc_y$ and $b_xc_y$ are edges.
\item\label{R3} There is an arc $a_x\to b_y$ if and only if $x_i\to y_i$ is an arc of $T_i$ for every $i$.
\end{enumerate}
There are no other edges or arcs; in particular, $A$ and $B$ are independent sets. Any two vertices of $F$ are joined by at most one edge or arc, so $F$ is a mixed graph.

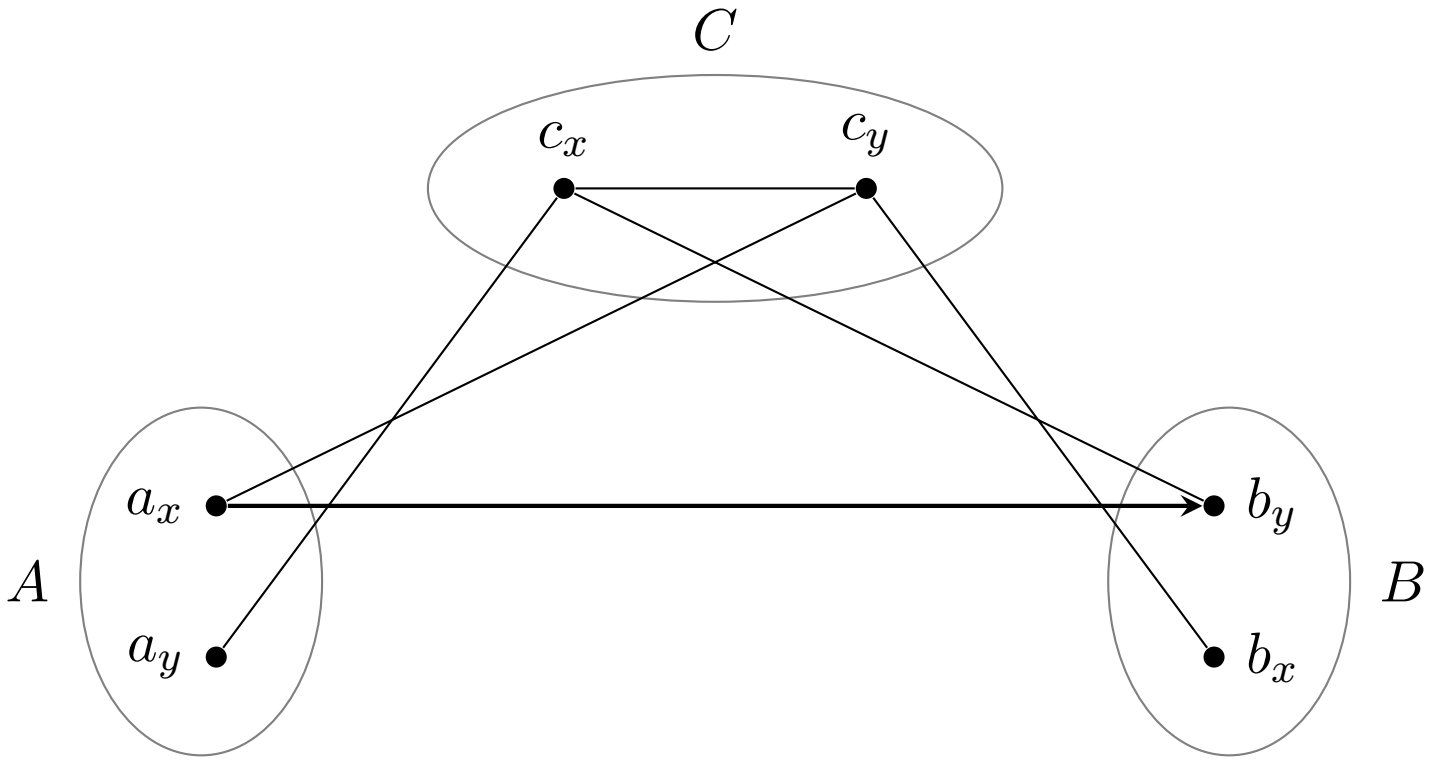
\begin{figure}[ht]
\centering
\begin{tikzpicture}[vtx/.style={circle,fill,inner sep=1.4pt},>=stealth]
\draw[gray] (0,2.6) ellipse (1.9 and 0.75);
\draw[gray] (-3.4,0) ellipse (0.8 and 1.15);
\draw[gray] (3.4,0) ellipse (0.8 and 1.15);
\node at (0,3.65) {$C$};
\node at (-4.55,0) {$A$};
\node at (4.55,0) {$B$};
\node[vtx,label=above:$c_x$] (cx) at (-1,2.6) {};
\node[vtx,label=above:$c_y$] (cy) at (1,2.6) {};
\node[vtx,label=left:$a_x$] (ax) at (-3.3,0.5) {};
\node[vtx,label=left:$a_y$] (ay) at (-3.3,-0.5) {};
\node[vtx,label=right:$b_y$] (by) at (3.3,0.5) {};
\node[vtx,label=right:$b_x$] (bx) at (3.3,-0.5) {};
\draw (cx)--(cy) (ax)--(cy) (ay)--(cx) (bx)--(cy) (by)--(cx);
\draw[->,thick] (ax)--(by);
\end{tikzpicture}
\caption{The edges and arcs of $F$ among the six vertices corresponding to two tuples $x,y\in X$ such that $x_i\to y_i$ is an arc of $T_i$ for every $i$.}
\label{fig:construction}
\end{figure}

The construction is illustrated in Figure~\ref{fig:construction}. Intuitively, the mixed graph $F[C]$ induced by $C$ is isomorphic to $H$, so by Lemma~\ref{lem:rigidity} every proper $r$-coloring of $F[C]$ is induced by the projection of $H$ onto one of the graphs $K_{r_i}$; the edges between $A\cup B$ and $C$ force $a_x$ and $b_x$ to receive the same color as $c_x$; and the arcs from $A$ to $B$ encode the arcs of $T_1,\dots,T_m$. The additional copies $A$ and $B$ of $X$ ensure that $F$ is collapsible.

We first collect some basic properties of $F$.

\begin{lemma}\label{lem:basic}
The mixed graph $F$ has the following properties.
\begin{enumerate}[label=\textup{(\roman*)}, ref=\textup{(\roman*)}, beginpenalty=10000, midpenalty=10000]
\item\label{basic:maps} $F\to T_i$ for every $i\in[m]$.
\item\label{basic:arcs} $F$ has an arc, all tails of arcs lie in $A$, and all heads lie in $B$; in particular, $F$ is collapsible.
\item\label{basic:chi} $\chi(F)=r$.
\item\label{basic:conn} $F$ is connected.
\end{enumerate}
\end{lemma}

\begin{proof}
For each $i$, define $\varphi_i\colon V(F)\to V(T_i)$ by
\[
\varphi_i(c_x)=\varphi_i(a_x)=\varphi_i(b_x)=x_i .
\]
By~\ref{R1} and~\ref{R2}, every edge of $F$ has the form $c_xc_y$, $a_xc_y$ or $b_xc_y$ with $x\sim_H y$, and $\varphi_i$ maps its ends to $x_i$ and $y_i$; since $x_i\ne y_i$ and $T_i$ is complete, $x_i$ and $y_i$ are adjacent in $T_i$. By~\ref{R3}, every arc of $F$ has the form $a_x\to b_y$, where $x_i\to y_i$ is an arc of $T_i$; since $\varphi_i(a_x)=x_i$ and $\varphi_i(b_y)=y_i$, it is mapped to an arc of $T_i$. This proves~\ref{basic:maps}.

Choosing an arc $x_i\to y_i$ in every $T_i$ gives tuples $x,y$ such that $a_x\to b_y$ is an arc of $F$. By~\ref{R3}, all tails lie in $A$ and all heads lie in $B$, and both sets are independent. This proves~\ref{basic:arcs}.

Let $j\in[m]$ satisfy $r_j=r$. By~\ref{basic:maps}, $\varphi_j$ is a homomorphism from $F$ to $T_j$; since adjacent vertices of $F$ have distinct images and $|V(T_j)|=r$, the map $\varphi_j$ is a proper $r$-coloring of $F$. Hence $\chi(F)\le r$. Conversely, since $[r]\subseteq V(T_i)$ for every $i$, we may define $x^{(t)}=(t,\dots,t)\in X$ for $t\in[r]$. Then $x^{(s)}\sim_H x^{(t)}$ for $s\ne t$, so by~\ref{R1} the vertices $c_{x^{(1)}},\dots,c_{x^{(r)}}$ form a clique of order $r$ in $F$. Hence $\chi(F)\ge r$. This proves~\ref{basic:chi}.

Finally, $H$ is connected: for tuples $x$ and $y$, choose $z_i\notin\{x_i,y_i\}$ for every $i$, which is possible because $r_i\ge3$; then $x\sim_H z\sim_H y$. Moreover, every $a_x$ and every $b_x$ is adjacent to $c_y$ for any $y$ with $x\sim_H y$. This proves~\ref{basic:conn}.
\end{proof}

\subsection{The Tur\'an density coefficient of \texorpdfstring{$F$}{F}}\label{sec:coefficient}

The next lemma is the main step in the proof of Theorem~\ref{thm:realization}. It is based on the coloring property in Lemma~\ref{lem:rigidity}.

\begin{lemma}\label{lem:target}
Let $T$ be a complete mixed graph on $[r]$. If $F\to T$, then $T_j\subseteq T$ for some $j\in[m]$ with $r_j=r$. In particular, $T_S$ is $F$-admissible.
\end{lemma}

\begin{proof}
Let $f\colon F\to T$ be a homomorphism. Since adjacent vertices of $F$ have distinct images and $T$ has $r$ vertices, the restriction of $f$ to $C$ is a proper $r$-coloring of $F[C]\cong H$. By Lemma~\ref{lem:rigidity}, there are an index $j$ with $r_j=r$ and a permutation $\pi$ of $[r]$ such that
\[
f(c_x)=\pi(x_j)\qquad(x\in X).
\]

Fix $x\in X$ and $t\in[r]\setminus\{x_j\}$. Choose $y$ with $y_j=t$ and $y_i\ne x_i$ for every $i\ne j$; then $x\sim_H y$. By~\ref{R2}, both $a_x$ and $b_x$ are adjacent to $c_y$, and $f(c_y)=\pi(y_j)=\pi(t)$; hence neither $f(a_x)$ nor $f(b_x)$ equals $\pi(t)$. Since this holds for every $t\in[r]\setminus\{x_j\}$ and $\pi$ is a permutation of $[r]$, we obtain $f(a_x),f(b_x)\in[r]\setminus\{\pi(t)\colon t\ne x_j\}=\{\pi(x_j)\}$, that is,
\begin{equation}\label{eq:samecolor}
f(a_x)=f(b_x)=\pi(x_j).
\end{equation}

Now let $u\to v$ be an arc of $T_j$. For every $i\ne j$, choose an arc $x_i\to y_i$ of $T_i$, and let $x_j=u$ and $y_j=v$. By~\ref{R3}, $a_x\to b_y$ is an arc of $F$. By~\eqref{eq:samecolor}, $f(a_x)=\pi(x_j)=\pi(u)$ and $f(b_y)=\pi(y_j)=\pi(v)$, so $\pi(u)\to\pi(v)$ is an arc of $T$. Thus $\pi$ maps every arc of $T_j$ to an arc of $T$ with the same direction. Since $T$ is complete, $\pi$ also maps every edge of $T_j$ to an edge or an arc of $T$. Hence $T_j\subseteq T$.

It remains to show that $F\not\to T_S$. Suppose, for a contradiction, that $F\to T_S$. By the first part, $T_j\subseteq T_S$ for some $j$ with $r_j=r$. Hence there is a permutation $\sigma$ of $[r]$ that maps every edge of $D(T_j)$ to an edge of $D(T_S)=S$. Let $w$ be a nonnegative unit eigenvector of $A(D(T_j))$ for $\lambda_1(D(T_j))$, and let $w'$ be the vector with $w'_{\sigma(\ell)}=w_\ell$ for every $\ell\in[r]$. Then $w'$ is also a nonnegative unit vector, and
\[
\lambda_1(D(T_j))=2\sum_{\ell\ell'\in E(D(T_j))}w_\ell w_{\ell'}\le2\sum_{\ell\ell'\in E(S)}w'_\ell w'_{\ell'}\le\lambda_1(S)=\lambda ,
\]
contradicting~\eqref{eq:competitor}.
\end{proof}

\begin{proof}[Proof of Theorem~\ref{thm:realization}]
By Lemma~\ref{lem:basic}, $F$ has an arc, is collapsible, and is not bipartite, since $\chi(F)=r\ge3$. Hence $1<\theta(F)<\infty$ by Theorem~\ref{thm:MYfacts}\ref{MY:interval}, and Proposition~\ref{prop:spectral} applies. We show that $\theta(F)=1+1/\lambda$.

For the upper bound, note that $\lambda>r-2\ge1$. Hence the graph $S=D(T_S)$ has an edge, so $T_S$ has an arc. By Lemmas~\ref{lem:target} and~\ref{lem:upper},
\[
\theta(F)\le 1+\frac{1}{\lambda_1(D(T_S))}=1+\frac1\lambda .
\]

For the lower bound, suppose that some $T'\in\cT_F$ satisfies $\lambda_1(D(T'))>\lambda$. Since a graph of order at most $r-1$ has spectral radius at most $r-2<\lambda$, $T'$ has at least $r$ vertices. On the other hand, $T'$ has at most $q(F)\le\chi(F)+1=r+1$ vertices by~\eqref{eq:qF} and Lemma~\ref{lem:basic}\ref{basic:chi}. Hence, after relabeling its vertices, $T'$ is one of $T_1,\dots,T_m$, and $F\to T'$ by Lemma~\ref{lem:basic}\ref{basic:maps}. Thus $T'$ is not $F$-admissible, which contradicts $T'\in\cT_F$. Therefore $L(F)\le\lambda$, and Proposition~\ref{prop:spectral} gives
\[
\theta(F)=1+\frac{1}{L(F)}\ge1+\frac1\lambda .
\]

By Lemma~\ref{lem:basic}, $F$ is connected and $\chi(F)=r$. Finally, let $m_r$ and $m_{r+1}$ be the numbers of mixed graphs in the list on $[r]$ and on $[r+1]$, respectively. Then
\[
|X|=r^{m_r}(r+1)^{m_{r+1}},\qquad |V(F)|=3|X|,\qquad m_r\le 3^{\binom r2},\qquad m_{r+1}\le 3^{\binom{r+1}2},
\]
and therefore \[ |V(F)|=3\,r^{m_r}(r+1)^{m_{r+1}}\le 3\,r^{3^{\binom r2}}(r+1)^{3^{\binom{r+1}2}} . \qedhere \]
\end{proof}

\begin{remark}\label{rem:smaller}
The mixed graph $F$ can be made much smaller. If $F\to T$ and $T\subseteq T'$, then $F\to T'$. Hence it suffices to use those members of the list $T_1,\dots,T_m$ that are minimal with respect to containment, one from each isomorphism class. For example, let $S$ be the path $P_3$ on three vertices, so that $r=3$ and $\lambda=\sqrt2$. Then the minimal members are the two tournaments on three vertices and the eight complete mixed graphs on four vertices whose directed support is $P_4$ or $K_{1,3}$, and the construction gives $|V(F)|=3\cdot3^2\cdot4^8$. In fact, the two tournaments suffice: by the proof of Proposition~\ref{prop:golden}, every collapsible mixed graph that admits homomorphisms to both of them also admits homomorphisms to the other eight mixed graphs. This gives $|V(F)|=3\cdot3^2=27$. A smaller mixed graph with the same Tur\'an density coefficient $1+1/\sqrt2$ is given in~\cite{MY}.
\end{remark}

\section{Prescribed algebraic degree}\label{sec:degree}

In this section we prove Theorem~\ref{thm:main}. We apply Theorem~\ref{thm:realization} to graphs obtained from a complete graph by deleting the edges of a path. Because of the symmetry of the path, the spectral radius of such a graph is a root of a polynomial of small degree. We first compute this polynomial and then determine when it is irreducible.

\subsection{Complete graphs with the edges of a path deleted}\label{sec:paths}

For integers $k,s\ge1$, let
\[
S_{k,s}=K_s\vee\overline{P_{2k}},\qquad r=2k+s .
\]
Here $P_{2k}$ is the path on $2k$ vertices, $\overline G$ denotes the complement of $G$, and $G\vee G'$ is the join of two disjoint graphs, obtained by adding all edges between them. Equivalently, $S_{k,s}$ is obtained from $K_r$ by deleting the $2k-1$ edges of a path on $2k$ vertices; the remaining $s$ vertices are \emph{universal}, that is, adjacent to all other vertices. The spectra of these graphs were also studied in~\cite{CH,LG,MCW}, and algebraic degrees of eigenvalues of graphs obtained from complete graphs by deleting edges were considered in~\cite{MSS}.

Since $S_{k,s}$ has $\binom r2-(2k-1)$ edges, the Rayleigh quotient of the all-ones vector gives
\[
\lambda_1(S_{k,s})\ge\frac{\one^{\tr}A(S_{k,s})\one}{\one^{\tr}\one}=\frac{r(r-1)-2(2k-1)}{r}=r-1-\frac{4k-2}{r}.
\]
Since $S_{k,s}$ is a proper subgraph of the connected graph $K_r$, strict monotonicity of the spectral radius gives $\lambda_1(S_{k,s})<r-1$. Consequently, whenever $r>4k-2$,
\begin{equation}\label{eq:Skswindow}
r-2<\lambda_1(S_{k,s})<r-1 .
\end{equation}

Let the vertices of the path be $1,\dots,2k$ in order. By the symmetry of the path, the partition of $V(S_{k,s})$ into the pairs $\{i,2k+1-i\}$, $1\le i\le k$, and the set $V(K_s)$ is \emph{equitable}, that is, for any two parts $P$ and $P'$, not necessarily distinct, all vertices of $P$ have the same number of neighbors in $P'$ (see~\cite{BH}). The matrix whose entries are these numbers of neighbors is called the \emph{quotient matrix} of the partition. To describe it, let $Q_k$ be the symmetric $k\times k$ matrix with entries
\[
(Q_k)_{ij}=\begin{cases}1, & |i-j|=1\ \text{or}\ i=j=k,\\ 0, & \text{otherwise.}\end{cases}
\]
On the path, the vertex $i\le k$ has exactly $(Q_k)_{ij}$ neighbors in the pair $\{j,2k+1-j\}$; the last diagonal entry corresponds to the middle edge of the path. In particular, $Q_1=[1]$. In $S_{k,s}$, the vertex $i$ is adjacent to all other vertices except its neighbors on the path, so it has $2-(I_k)_{ij}-(Q_k)_{ij}$ neighbors in the pair $\{j,2k+1-j\}$ and $s$ neighbors in $V(K_s)$. Every vertex of $K_s$ has two neighbors in each pair and $s-1$ neighbors in $V(K_s)$. Hence the quotient matrix is
\[
R_{k,s}=\begin{pmatrix}2J-I_k-Q_k & s\,\one\\ 2\,\one^{\tr} & s-1\end{pmatrix}.
\]
We shall see in Lemma~\ref{lem:perronpoly} that the characteristic polynomial of $R_{k,s}$ is the polynomial $f_{k,s}$ defined by
\begin{align}
q_k(t)&=\det(tI_k+I_k+Q_k),\notag\\
p_k(t)&=2\,\one^{\tr}\adj(tI_k+I_k+Q_k)\,\one,\notag\\
f_{k,s}(t)&=(t+1)\bigl(q_k(t)-p_k(t)\bigr)-s\,q_k(t).\label{eq:fks}
\end{align}
Here $\adj(Y)$ denotes the adjugate of a square matrix $Y$; if $Y$ is invertible, then $\adj(Y)=\det(Y)\,Y^{-1}$. These polynomials have integer coefficients. The polynomial $q_k$ is monic of degree $k$, the polynomial $p_k$ has degree at most $k-1$, and $f_{k,s}$ is monic of degree $k+1$. For $k\le3$, the polynomials $q_k$ and $p_k$ are as follows.
\begin{center}
\begin{tabular}{ccc}
\toprule
$k$ & $q_k(t)$ & $p_k(t)$\\
\midrule
$1$ & $t+2$ & $2$\\
$2$ & $t^2+3t+1$ & $4t+2$\\
$3$ & $t^3+4t^2+3t-1$ & $6t^2+8t-2$\\
\bottomrule
\end{tabular}
\end{center}
For example, $S_{1,s}$ is obtained from $K_{s+2}$ by deleting one edge, and $f_{1,s}(t)=(t+1)t-s(t+2)=t^2-(s-1)t-2s$.

\begin{lemma}\label{lem:perronpoly}
The polynomial $f_{k,s}$ is the characteristic polynomial of $R_{k,s}$. Its largest root is $\lambda_1(S_{k,s})$. This root is simple and exceeds $1$. All other roots of $f_{k,s}$ are real and lie in $(-3,1)$.
\end{lemma}

\begin{proof}
Let $b=(2,\dots,2,s)^{\tr}\in\R^{k+1}$. Then
\[
tI-R_{k,s}=Y-\one b^{\tr},\qquad\text{where}\quad Y=\begin{pmatrix}tI_k+I_k+Q_k & 0\\ 0 & t+1\end{pmatrix}.
\]
We have $\det Y=(t+1)\,q_k(t)$. If $\det Y\ne0$, then the matrix determinant lemma gives
\begin{align*}
\det(tI-R_{k,s})&=\det(Y)\bigl(1-b^{\tr}Y^{-1}\one\bigr)\\
&=(t+1)\,q_k(t)\Bigl(1-2\,\one^{\tr}(tI_k+I_k+Q_k)^{-1}\one-\frac{s}{t+1}\Bigr)\\
&=(t+1)\,q_k(t)\Bigl(1-\frac{p_k(t)}{q_k(t)}-\frac{s}{t+1}\Bigr)\\
&=(t+1)\bigl(q_k(t)-p_k(t)\bigr)-s\,q_k(t)=f_{k,s}(t).
\end{align*}
Both sides are polynomials, so the identity holds for all $t$.

Let $W$ be the space of vectors that are constant on each part of the partition. Since the partition is equitable, $W$ is invariant under $A(S_{k,s})$, and $A(S_{k,s})$ acts on it by $R_{k,s}$. Hence $f_{k,s}$ divides the characteristic polynomial of $A(S_{k,s})$. In particular, all roots of $f_{k,s}$ are real. The graph $S_{k,s}$ is connected, so by the Perron--Frobenius theorem $\lambda_1(S_{k,s})$ is a simple eigenvalue of $A(S_{k,s})$ with a positive eigenvector, which is unique up to scaling. The automorphisms of $S_{k,s}$ that reverse the path or permute the vertices of $K_s$ preserve this vector, so it lies in $W$, and hence $\lambda_1(S_{k,s})$ is a root of $f_{k,s}$. Since $f_{k,s}$ divides the characteristic polynomial of $A(S_{k,s})$, this is the largest root of $f_{k,s}$, and it is simple. Since $S_{k,s}$ contains a path with two edges, $\lambda_1(S_{k,s})\ge\sqrt2>1$.

It remains to show that all eigenvalues of $A(S_{k,s})$ except the largest one lie in $(-3,1)$. Let $C=A(\overline{S_{k,s}})$, so that $A(S_{k,s})=J-I-C$. The graph $\overline{S_{k,s}}$ consists of the path $P_{2k}$ and $s$ isolated vertices. The eigenvalues of $P_{2k}$ are $2\cos(\ell\pi/(2k+1))$, $1\le\ell\le2k$ (see~\cite{BH}), so all eigenvalues of $C$ lie in $(-2,2)$. Therefore every unit vector $x$ satisfies
\[
x^{\tr}A(S_{k,s})x=(\one^{\tr}x)^2-1-x^{\tr}Cx>-3 ,
\]
so the smallest eigenvalue of $A(S_{k,s})$ is greater than $-3$. If, in addition, $\one^{\tr}x=0$, then
\[
x^{\tr}A(S_{k,s})x=-1-x^{\tr}Cx<1 .
\]
The vectors $x$ with $\one^{\tr}x=0$ form a subspace of codimension one. By the min--max principle, the second largest eigenvalue of $A(S_{k,s})$ is at most the maximum of $x^{\tr}A(S_{k,s})x$ over all unit vectors $x$ in this subspace, so it is less than $1$.
\end{proof}

We next express $q_k$ and $p_k$ in terms of Chebyshev polynomials. Let $U_j$ denote the Chebyshev polynomials of the second kind, defined by $U_{-1}=0$, $U_0=1$ and $U_{j+1}(x)=2xU_j(x)-U_{j-1}(x)$. They satisfy
\[
U_j(\cos\phi)=\frac{\sin((j+1)\phi)}{\sin\phi}\qquad(0<\phi<\pi).
\]

\begin{lemma}\label{lem:chebyshev}
Let $z=t+1$, and let $V_j=U_j(z/2)$ for $j\ge-1$. Then
\begin{align}
q_k(t)&=V_k+V_{k-1},\label{eq:qcheb}\\
(z+2)\,p_k(t)&=2kV_k+2(k+1)V_{k-1}.\label{eq:pcheb}
\end{align}
\end{lemma}

\begin{proof}
Let $D_k=q_k(t)=\det(zI_k+Q_k)$ and $D_0=1$. Expanding along the first row of the tridiagonal matrix $zI_k+Q_k$ gives $D_k=zD_{k-1}-D_{k-2}$ for $k\ge2$, with $D_1=z+1$. The right-hand side of~\eqref{eq:qcheb} satisfies the same recurrence, because $V_{j+1}=zV_j-V_{j-1}$, and it has the same initial values, because $V_0+V_{-1}=1=D_0$ and $V_1+V_0=z+1=D_1$. This proves~\eqref{eq:qcheb}. Since $zV_{k-1}=V_k+V_{k-2}$, it follows that
\begin{equation}\label{eq:DV}
D_k+D_{k-1}=V_k+2V_{k-1}+V_{k-2}=(z+2)V_{k-1}\qquad(k\ge1).
\end{equation}

To prove~\eqref{eq:pcheb}, let $N=zI_k+Q_k$, and suppose first that $N$ is invertible and $z\ne-2$. Since every row of $Q_k$ sums to $2$ except the first, which sums to $1$, we have
\[
N\one=(z+2)\one-e_1 ,
\]
which implies
\[
N^{-1}\one=\frac{\one+N^{-1}e_1}{z+2},\qquad \one^{\tr}N^{-1}e_1=\frac{1+e_1^{\tr}N^{-1}e_1}{z+2},
\]
where the second equality uses the symmetry of $N$. Deleting the first row and the first column of $N$ gives $zI_{k-1}+Q_{k-1}$, so $e_1^{\tr}N^{-1}e_1=D_{k-1}/D_k$ by Cramer's rule. Hence, by~\eqref{eq:DV},
\[
\one^{\tr}N^{-1}e_1=\frac{D_k+D_{k-1}}{(z+2)D_k}=\frac{V_{k-1}}{D_k}.
\]
Multiplying the first equality by $\one^{\tr}$ on the left, we obtain
\[
\one^{\tr}N^{-1}\one=\frac{\one^{\tr}\one+\one^{\tr}N^{-1}e_1}{z+2}=\frac{1}{z+2}\Bigl(k+\frac{V_{k-1}}{D_k}\Bigr).
\]
Since $p_k(t)=2\,\one^{\tr}\adj(N)\,\one=2D_k\,\one^{\tr}N^{-1}\one$ and $D_k=V_k+V_{k-1}$, this gives
\[
(z+2)\,p_k(t)=2kD_k+2V_{k-1}=2kV_k+2(k+1)V_{k-1}.
\]
Both sides are polynomials, so this identity holds for all $z$, including the excluded values. This proves~\eqref{eq:pcheb}.
\end{proof}

\subsection{Proof of Theorem~\texorpdfstring{\ref{thm:main}}{1.2}}\label{sec:irreducible}

We first determine when $f_{k,s}$ is irreducible. By Lemma~\ref{lem:perronpoly}, all roots of $f_{k,s}$ except the largest one lie in $(-3,1)$, an interval of length four. If $f_{k,s}$ is reducible, then it has an irreducible factor all of whose roots lie in this interval. After a shift of the variable, the following result of Kronecker applies to such a factor.

\begin{lemma}[\cite{Kronecker}]\label{lem:kronecker}
Suppose that all roots of a monic polynomial $g$ with integer coefficients are real and lie in $[-2,2]$. Then for every root $\alpha$ of $g$ there are coprime integers $a$ and $n\ge1$ such that $\alpha=2\cos(2\pi a/n)$.
\end{lemma}

We use Lemma~\ref{lem:kronecker} to show that $t+2$ is the only possible factor of this kind.

\begin{theorem}\label{thm:irreducible}
Let $k$ and $s$ be positive integers. The polynomial $f_{k,s}$ is irreducible over $\Q$ except in the following two cases:
\begin{enumerate}[label=\textup{(\roman*)}, ref=\textup{(\roman*)}]
\item\label{irr:zero} $k\equiv0\pmod3$ and $s=2k-1$;
\item\label{irr:two} $k\equiv2\pmod3$ and $s=2k+1$.
\end{enumerate}
In these two cases, $f_{k,s}$ is divisible by $t+2$. Consequently, $\degQ(\lambda_1(S_{k,s}))=k+1$ if and only if neither~\ref{irr:zero} nor~\ref{irr:two} holds.
\end{theorem}

\begin{proof}
Let $z=t+1$ and $V_j=U_j(z/2)$, and let $\beta(z)=2s+(2k+s-2)z-z^2$. By~\eqref{eq:fks} and Lemma~\ref{lem:chebyshev},
\begin{align*}
(z+2)\,f_{k,s}(t)&=(z-s)(z+2)\,q_k(t)-z(z+2)\,p_k(t)\\
&=\bigl((z-s)(z+2)-2kz\bigr)(V_k+V_{k-1})-2zV_{k-1}.
\end{align*}
Since $(z-s)(z+2)-2kz=-\beta(z)$, this gives
\begin{equation}\label{eq:fcheb}
-(z+2)\,f_{k,s}(t)=\beta(z)\,(V_k+V_{k-1})+2zV_{k-1}.
\end{equation}

We first show that $-2$ is a root of $f_{k,s}$ if and only if~\ref{irr:zero} or~\ref{irr:two} holds. For $t=-2$ we have $z=-1$ and $\beta(-1)=s-2k+1$. The recurrence $V_{j+1}=-V_j-V_{j-1}$ with $V_{-1}=0$ and $V_0=1$ shows that $V_j$ equals $1$, $-1$ or $0$ if $j\equiv0$, $1$ or $2\pmod3$, respectively. Hence~\eqref{eq:fcheb} gives
\[
f_{k,s}(-2)=\begin{cases}2k-1-s, & k\equiv0\pmod3,\\ 2, & k\equiv1\pmod3,\\ s-2k-1, & k\equiv2\pmod3,\end{cases}
\]
which proves the claim. Since $f_{k,s}$ has degree $k+1\ge2$, it is reducible in the cases~\ref{irr:zero} and~\ref{irr:two}.

Now suppose that $f_{k,s}$ is reducible. By Gauss's lemma, $f_{k,s}$ is a product of at least two monic irreducible polynomials with integer coefficients. The largest root of $f_{k,s}$ is simple by Lemma~\ref{lem:perronpoly}, so one of these polynomials, say $g$, does not have it as a root. By Lemma~\ref{lem:perronpoly}, all roots of $g$ are real and lie in $(-3,1)$, so all roots of the polynomial $g(z-1)$ in $z$ are real and lie in $(-2,2)$. By Lemma~\ref{lem:kronecker}, one of them is $2\cos(2\pi a/n)$ for some coprime integers $a$ and $n\ge1$. The numbers $2\cos(2\pi a/n)$ and $2\cos(2\pi/n)$ are conjugate, so $-1+2\cos(2\pi/n)$ is also a root of $g$. Thus $f_{k,s}(z-1)=0$ for $z=2\cos(2\pi/n)$, and $n\ge3$ because $-2<z<2$.

Suppose that $n\ge5$, and let $\phi=2\pi/n$. Then $0<\phi<\pi/2$, so $0<z<2$. Since $k,s\ge1$, we have
\[
\beta(z)\ge2+z-z^2=(2-z)(1+z)>0 .
\]
Moreover, $V_j=\sin((j+1)\phi)/\sin\phi$. Since $\sin((k+1)\phi)+\sin(k\phi)=2\sin((2k+1)\phi/2)\cos(\phi/2)$ and $\sin\phi=2\sin(\phi/2)\cos(\phi/2)$, we obtain
\[
V_{k-1}=\frac{\sin(2k\pi/n)}{\sin(2\pi/n)}\qquad\text{and}\qquad V_k+V_{k-1}=\frac{\sin((2k+1)\pi/n)}{\sin(\pi/n)} .
\]
The function $x\mapsto\sin(x\pi/n)$ changes sign only at multiples of $n$, and no multiple of $n$ lies strictly between the consecutive integers $2k$ and $2k+1$. Hence $\sin(2k\pi/n)$ and $\sin((2k+1)\pi/n)$ do not have opposite signs, and they are not both $0$, because $n$ does not divide both $2k$ and $2k+1$. Since $\beta(z)$, $z$, $\sin(\pi/n)$ and $\sin(2\pi/n)$ are positive, the right-hand side of~\eqref{eq:fcheb} is not $0$, which contradicts $f_{k,s}(z-1)=0$.

Suppose that $n=4$. Then $z=0$ and $\beta(0)=2s$, so~\eqref{eq:fcheb} gives $f_{k,s}(-1)=-s(V_k+V_{k-1})$. The recurrence $V_{j+1}=-V_{j-1}$ with $V_{-1}=0$ and $V_0=1$ shows that one of $V_{k-1}$ and $V_k$ is $0$ and the other is $1$ or $-1$. Hence $f_{k,s}(-1)\ne0$, a contradiction.

Therefore $n=3$ and $z=-1$, so $-2$ is a root of $f_{k,s}$, and~\ref{irr:zero} or~\ref{irr:two} holds.

Finally, $\lambda_1(S_{k,s})$ is a root of $f_{k,s}$ by Lemma~\ref{lem:perronpoly}. If $f_{k,s}$ is irreducible, then $\lambda_1(S_{k,s})$ has degree $k+1$. In the cases~\ref{irr:zero} and~\ref{irr:two}, $\lambda_1(S_{k,s})$ is a root of $f_{k,s}(t)/(t+2)$, so it has degree at most $k$.
\end{proof}

We now prove Theorem~\ref{thm:main}.

\begin{proof}[Proof of Theorem~\ref{thm:main}]
For $d=1$, let $F_n$ be the complete graph on $n+2$ vertices with one edge replaced by an arc. It is connected, and $\theta(F_n)=1+1/n$ by Theorem~\ref{thm:MYfacts}\ref{MY:onearc}, which proves both assertions.

Now let $d\ge2$ and $k=d-1$, and let $s\ge2k$ be an integer with $s\ne2k+1$. Then $r=2k+s>4k-2$, so~\eqref{eq:Skswindow} applies, and by Theorem~\ref{thm:irreducible} the number $\lambda=\lambda_1(S_{k,s})$ is algebraic of degree $k+1=d$.

Theorem~\ref{thm:realization} now gives a connected mixed graph $F$ with $\theta(F)=1+1/\lambda$. In particular, $1<\theta(F)<\infty$. The numbers $\theta(F)$ and $\lambda$ generate the same field, because
\[
\theta(F)=1+\lambda^{-1}\qquad\text{and}\qquad\lambda=(\theta(F)-1)^{-1}.
\]
Hence $\degQ(\theta(F))=d$. For $s=2k$ we have $r=4k=4(d-1)=r_d$. In this case, by Theorem~\ref{thm:realization}, $\chi(F)=r_d$, and the bound on $|V(F)|$ with $r=r_d$ gives~\eqref{eq:orderbound}.

It remains to prove the second assertion. For $n\ge1$, let $F_n$ be the mixed graph obtained above for $s=2k+1+n$. By~\eqref{eq:Skswindow}, applied to $S_{k,s}$ and to $S_{k,s+1}$, we have
\[
\lambda_1(S_{k,s})<2k+s-1<\lambda_1(S_{k,s+1})\qquad\text{for every integer }s\ge2k .
\]
Hence the numbers $\lambda_1(S_{k,s})$ are strictly increasing in $s$ and tend to infinity. Therefore the numbers $\theta(F_n)=1+1/\lambda_1(S_{k,2k+1+n})$ are strictly decreasing and converge to $1$, and each of them has algebraic degree $d$.
\end{proof}

\section{The set of Tur\'an density coefficients}\label{sec:accumulation}

In this section we study the set of all finite values of $\theta(F)$. We first prove Theorem~\ref{thm:fields}. Then we show that $1$ is the only accumulation point of this set, bound the algebraic degree of its elements, and determine its largest elements.

\subsection{Proof of Theorem~\texorpdfstring{\ref{thm:fields}}{1.4}}\label{sec:fields}

Estes~\cite{Estes} proved that every algebraic integer whose conjugates are all real is an eigenvalue of a graph, and Salez~\cite{Salez} proved that the graph can be chosen to be a tree. These results do not suffice here: we need the spectral radius itself to generate the given field, and no tree with at least four vertices satisfies the condition in Theorem~\ref{thm:realization}.  

The idea of the proof is to delete from a large complete graph the edges of several disjoint regular graphs of different degrees. The spectral radius of the resulting graph is determined by the orders and the degrees of these regular graphs. We show that the orders can be chosen so that the spectral radius generates a given totally real number field.

For a number field $K$, let $\mathcal O_K$ be its ring of integers. We need the following theorem of Minkowski and an approximation result that follows from it.

\begin{lemma}[\cite{Neukirch}]\label{lem:minkowski}
Let $w_1,\dots,w_d\in\R^d$ be linearly independent, and let $X\subseteq\R^d$ be a convex set with $X=-X$. If the volume of $X$ is greater than $2^d\lvert\det(w_1,\dots,w_d)\rvert$, then there are integers $a_1,\dots,a_d$, not all zero, such that $a_1w_1+\dots+a_dw_d\in X$.
\end{lemma}

\begin{lemma}\label{lem:approx}
Let $K\subseteq\R$ be a totally real number field of degree $d\ge2$, and let $\sigma_1,\dots,\sigma_d$ be its embeddings into $\R$, where $\sigma_1$ is the inclusion map. Let $N$ be a positive integer, and let $y_2,\dots,y_d$, $c$ and $\eta>0$ be real numbers. Then there is $z\in N\mathcal O_K$ such that $z>c$ and $|\sigma_i(z)-y_i|<\eta$ for $2\le i\le d$.
\end{lemma}

\begin{proof}
Let $\omega_1,\dots,\omega_d$ be a $\Z$-basis of $\mathcal O_K$, and let $C=\max_{i,j}|\sigma_i(\omega_j)|$. The $d\times d$ matrix with entries $\sigma_i(\omega_j)$ is invertible, so its columns $w_1,\dots,w_d$ are linearly independent. Let $\varepsilon>0$. For $M>0$, the convex set of all $x\in\R^d$ with $|x_1|<M$ and $|x_i|<\varepsilon$ for $2\le i\le d$ has volume $2^dM\varepsilon^{d-1}$. Hence, for sufficiently large $M$, Lemma~\ref{lem:minkowski} gives integers $a_1,\dots,a_d$, not all zero, such that $a_1w_1+\dots+a_dw_d$ lies in this set. Then $u=a_1\omega_1+\dots+a_d\omega_d$ is a nonzero element of $\mathcal O_K$ with $|\sigma_i(u)|<\varepsilon$ for $2\le i\le d$. The norm $\sigma_1(u)\cdots\sigma_d(u)$ of $u$ is a nonzero integer, so $|u|=|\sigma_1(u)|>\varepsilon^{-(d-1)}$.

Choose such an element $u$ for some $\varepsilon$ with $dNC\varepsilon<\eta/2$. For $1\le j\le d$, let
\[
v_j=\bigl(\sigma_2(Nu\omega_j),\dots,\sigma_d(Nu\omega_j)\bigr)\in\R^{d-1}.
\]
Since the matrix with entries $\sigma_i(\omega_j)$ is invertible, $\sigma_i(Nu\omega_j)=N\sigma_i(u)\sigma_i(\omega_j)$ and $\sigma_i(u)\ne0$, the matrix with entries $\sigma_i(Nu\omega_j)$ is also invertible. Hence $v_1,\dots,v_d$ span $\R^{d-1}$, and there are real numbers $t_1,\dots,t_d$ with $(y_2,\dots,y_d)=\sum_{j=1}^dt_jv_j$. Let $m_j$ be an integer with $|m_j-t_j|\le1$, and let $z_0=\sum_{j=1}^dm_jNu\omega_j$. Then $z_0\in N\mathcal O_K$. Since every coordinate of $v_j$ has absolute value at most $NC\varepsilon$, we have $|\sigma_i(z_0)-y_i|\le dNC\varepsilon<\eta/2$ for $2\le i\le d$.

Finally, by the first paragraph of the proof, applied with a sufficiently small $\varepsilon$, there is a nonzero $u'\in\mathcal O_K$ such that $|\sigma_i(u')|<\eta/(2N)$ for $2\le i\le d$ and $N|u'|>c-z_0$. Replacing $u'$ by $-u'$ if necessary, we may assume that $u'>0$. Then $z=z_0+Nu'$ has the required properties.
\end{proof}

\begin{proof}[Proof of Theorem~\ref{thm:fields}]
First let $F$ be a mixed graph with at least one arc and $1<\theta(F)<\infty$. By Proposition~\ref{prop:spectral}, $\theta(F)=1+1/\lambda_1(S)$ for some graph $S$ with at least one edge, and hence $\Q(\theta(F))=\Q(\lambda_1(S))$. All conjugates of $\lambda_1(S)$ are eigenvalues of the symmetric matrix $A(S)$, so they are real. Thus $\Q(\theta(F))$ is totally real.

Now let $K\subseteq\R$ be a totally real number field of degree $d$. If $d=1$, then $K=\Q$. For $m\ge1$, the mixed graph obtained from the complete graph on $m+2$ vertices by replacing one edge by an arc has coefficient $1+1/m$ by Theorem~\ref{thm:MYfacts}\ref{MY:onearc}, and these numbers converge to $1$.

Let $d\ge2$. By Theorem~\ref{thm:realization}, it suffices to find graphs $S$ satisfying~\eqref{eq:window} such that $\Q(\lambda_1(S))=K$ and $\lambda_1(S)$ is arbitrarily large. Let $\sigma_1,\dots,\sigma_d$ be as in Lemma~\ref{lem:approx}, and let $b=d!$, $k_i=ib$ for $0\le i\le d-1$, and $\delta=1/(4d)$. The numbers $k_0,\dots,k_{d-1}$ will be the degrees of the regular graphs. By Lemma~\ref{lem:approx} with $N=b^d$, $\eta=\frac14\delta$ and $y_{i+1}=\frac34\delta-k_i$ for $1\le i\le d-1$, there are arbitrarily large numbers $z\in b^d\mathcal O_K$ such that the numbers $\delta_i=\sigma_{i+1}(z)+k_i$ satisfy
\begin{equation}\label{eq:deltai}
\frac\delta2<\delta_i<\delta\qquad(1\le i\le d-1).
\end{equation}
For such a number $z$, let
\[
P(x)=\prod_{i=1}^d\bigl(x-\sigma_i(z)\bigr)=(x-z)\prod_{l=1}^{d-1}(x+k_l-\delta_l).
\]
Up to sign, the coefficient of $x^{d-j}$ in $P$ is the $j$-th elementary symmetric function of the numbers $\sigma_i(z)$. Since $z\in b^d\mathcal O_K$, it is an integer divisible by $b^d$ for every $j\ge1$. Hence $P$ has integer coefficients and $P(x)\equiv x^d\pmod{b^d}$. We next define the orders of the regular graphs so that the spectral radius of the resulting graph is $z-1$. For $0\le i\le d-1$, let
\begin{equation}\label{eq:ni}
n_i=-\frac{P(-k_i)}{\prod_{j\ne i}(k_j-k_i)},
\end{equation}
where $j$ ranges over $\{0,\dots,d-1\}\setminus\{i\}$. The denominator equals $\pm b^{d-1}\,i!\,(d-1-i)!$, and it divides $b^d$ because $i!\,(d-1-i)!$ divides $(d-1)!$ and $(d-1)!$ divides $b$. Moreover, $P(-k_i)\equiv(-ib)^d\equiv0\pmod{b^d}$. Hence $n_i$ is an integer. Since $k_0=0$, we have
\[
P(0)=-z\prod_{l=1}^{d-1}(k_l-\delta_l)\qquad\text{and}\qquad\prod_{j\ne0}(k_j-k_0)=\prod_{l=1}^{d-1}k_l,
\]
and, for $1\le i\le d-1$,
\[
P(-k_i)=(z+k_i)\,\delta_i\prod_{l\ne i}(k_l-k_i-\delta_l)\qquad\text{and}\qquad\prod_{j\ne i}(k_j-k_i)=-k_i\prod_{l\ne i}(k_l-k_i),
\]
where $l$ ranges over $\{1,\dots,d-1\}\setminus\{i\}$. Hence, by~\eqref{eq:ni},
\begin{equation}\label{eq:nivalues}
\begin{aligned}
n_0&=z\prod_{l=1}^{d-1}\Bigl(1-\frac{\delta_l}{k_l}\Bigr),\\
n_i&=(z+k_i)\,\frac{\delta_i}{k_i}\prod_{l\ne i}\Bigl(1-\frac{\delta_l}{k_l-k_i}\Bigr)\qquad(1\le i\le d-1).
\end{aligned}
\end{equation}
Since $k_l\ge b\ge2$ and $|k_l-k_i|\ge b\ge2$ for $l\ne i$, it follows from~\eqref{eq:deltai} that every factor in these products is at least $1-\delta/2$. Since $\delta_i>\delta/2$, every $n_i$ is positive, and $n_i\to\infty$ as $z\to\infty$.

Suppose that $z$ is so large that $n_i\ge k_i+1$ for every $i$. Since $k_i$ is even, there is a $k_i$-regular graph $H_i$ on $n_i$ vertices. Let $S$ be the complement of the disjoint union of $H_0,\dots,H_{d-1}$, and let $r=n_0+\dots+n_{d-1}$ be its order. The partition of $V(S)$ into the sets $V(H_0),\dots,V(H_{d-1})$ is equitable, because every vertex of $H_i$ has $n_i-1-k_i$ neighbors in $V(H_i)$ and $n_j$ neighbors in $V(H_j)$ for $j\ne i$. Hence its quotient matrix is $R=\one n^{\tr}-\diag(1+k_0,\dots,1+k_{d-1})$, where $n=(n_0,\dots,n_{d-1})^{\tr}$. For $x=t+1$, the matrix determinant lemma gives
\[
\det(tI-R)=\prod_{i=0}^{d-1}(x+k_i)\Bigl(1-\sum_{i=0}^{d-1}\frac{n_i}{x+k_i}\Bigr)=\prod_{i=0}^{d-1}(x+k_i)-\sum_{i=0}^{d-1}n_i\prod_{j\ne i}(x+k_j).
\]
The right-hand side is a monic polynomial of degree $d$ in $x$, and by~\eqref{eq:ni} its value at $-k_i$ is $-n_i\prod_{j\ne i}(k_j-k_i)=P(-k_i)$ for every $i$. Since $P$ is also monic of degree $d$ and $k_0,\dots,k_{d-1}$ are distinct, the right-hand side equals $P(x)$. Hence the eigenvalues of $R$ are the numbers $\sigma_i(z)-1$, $1\le i\le d$. Since $\sigma_i(z)<0<z$ for $i\ge2$ by~\eqref{eq:deltai}, the largest of them is $z-1$.

The diagonal entries of $R$ are nonnegative and all other entries are positive. By the Perron--Frobenius theorem, $R$ has a positive eigenvector for $z-1$. The corresponding vector that is constant on each part is a positive eigenvector of $A(S)$ for $z-1$. The graph $S$ is connected, because the vertices of $H_0$ are universal. Hence $\lambda_1(S)=z-1$, again by the Perron--Frobenius theorem. Moreover, the number of indices $i$ with $\sigma_i(z)=z$ is $[K:\Q(z)]$. Since $\sigma_i(z)\ne z$ for $i\ge2$, this number is $1$, and therefore $\Q(\lambda_1(S))=\Q(z)=K$.

It remains to verify~\eqref{eq:window}. Since $S$ is a proper subgraph of the connected graph $K_r$, we have $\lambda_1(S)<r-1$. The average degree of $S$ is $r-1-\frac1r\sum_{i=1}^{d-1}n_ik_i$, so $\lambda_1(S)>r-2$ if $\sum_{i=1}^{d-1}n_ik_i<r$. For $1\le i\le d-1$, by~\eqref{eq:deltai} and~\eqref{eq:nivalues},
\[
n_ik_i=(z+k_i)\,\delta_i\prod_{l\ne i}\Bigl(1-\frac{\delta_l}{k_l-k_i}\Bigr)\le(z+k_{d-1})\,\delta(1+\delta)^{d-2}.
\]
Since $(d-1)\delta<\frac14$ and $(1+\delta)^{d-2}\le e^{(d-2)\delta}<e^{1/4}$, we obtain
\[
\sum_{i=1}^{d-1}n_ik_i\le(d-1)(z+k_{d-1})\,\delta(1+\delta)^{d-2}<\tfrac14e^{1/4}(z+k_{d-1})<\tfrac13(z+k_{d-1}).
\]
On the other hand, by~\eqref{eq:deltai}, \eqref{eq:nivalues} and Bernoulli's inequality,
\[
r\ge n_0\ge z(1-\delta)^{d-1}\ge z\bigl(1-(d-1)\delta\bigr)>\tfrac34z .
\]
If $z\ge k_{d-1}$, then $\sum_{i=1}^{d-1}n_ik_i<\frac23z<r$, and hence $S$ satisfies~\eqref{eq:window}. Since $z$ can be chosen arbitrarily large, this completes the proof.
\end{proof}

\subsection{Accumulation points and degree bounds}\label{sec:bounds}

To study the accumulation points and to bound the algebraic degree, we use the following consequence of the variational characterization.

\begin{lemma}\label{lem:order}
Let $F$ be a mixed graph with at least one arc and $1<\theta(F)<\infty$. Then there is $T\in\cT_F$ such that $\theta(F)=1+1/\lambda_1(S)$ for the graph $S=D(T)$. If $r$ is the order of $S$, then
\[
r\le\chi(F)+1\qquad\text{and}\qquad\lambda_1(S)\ge\chi(F)-2\ge r-3 .
\]
\end{lemma}

\begin{proof}
By Proposition~\ref{prop:spectral}, there is $T\in\cT_F$ with $\theta(F)=1+1/\lambda_1(D(T))$, and $r\le q(F)\le\chi(F)+1$ by~\eqref{eq:qF}. If $\chi(F)\ge3$, then Theorem~\ref{thm:MYfacts}\ref{MY:upper} gives $1/\lambda_1(S)=\theta(F)-1\le1/(\chi(F)-2)$, that is, $\lambda_1(S)\ge\chi(F)-2$. If $\chi(F)=2$, then $\lambda_1(S)>0=\chi(F)-2$.
\end{proof}

\begin{proposition}\label{prop:accumulation}
For every $\varepsilon>0$, only finitely many numbers in $[1+\varepsilon,\infty)$ are of the form $\theta(F)$ for a mixed graph $F$ with at least one arc. Consequently, $1$ is the only accumulation point of the set of finite values of $\theta(F)$.
\end{proposition}

\begin{proof}
Let $F$ be a mixed graph with at least one arc and $1+\varepsilon\le\theta(F)<\infty$, and let $S$ and $r$ be as in Lemma~\ref{lem:order}. Then $\lambda_1(S)=1/(\theta(F)-1)\le1/\varepsilon$, and hence $r\le\lambda_1(S)+3\le3+1/\varepsilon$. There are only finitely many graphs of order at most $3+1/\varepsilon$, which proves the first assertion. Since $\theta(F)\ge1$ for every $F$, it follows that no real number other than $1$ is an accumulation point. By Theorem~\ref{thm:main}, $1$ is an accumulation point.
\end{proof}

\begin{corollary}\label{cor:degree}
Let $F$ be a mixed graph with at least one arc and $1<\theta(F)<\infty$. Then
\begin{equation}\label{eq:degbound}
\degQ(\theta(F))\le\chi(F)+1\qquad\text{and}\qquad\degQ(\theta(F))\le3+\frac{1}{\theta(F)-1}.
\end{equation}
\end{corollary}

\begin{proof}
Let $S$ and $r$ be as in Lemma~\ref{lem:order}. Since $\theta(F)=1+1/\lambda_1(S)$, the numbers $\theta(F)$ and $\lambda_1(S)$ generate the same field. The number $\lambda_1(S)$ is a root of the characteristic polynomial of $A(S)$, which has integer coefficients and degree $r$. Hence $\degQ(\theta(F))=\degQ(\lambda_1(S))\le r$. By Lemma~\ref{lem:order}, $r\le\chi(F)+1$ and $r\le\lambda_1(S)+3=3+1/(\theta(F)-1)$, which proves~\eqref{eq:degbound}.
\end{proof}

Both bounds in Corollary~\ref{cor:degree} are best possible up to a constant factor. Indeed, let $d\ge2$, and let $F$ be the mixed graph given by Theorem~\ref{thm:realization} for $S=S_{d-1,2d-2}$. As shown in the proof of Theorem~\ref{thm:main}, $\degQ(\theta(F))=d$ and $\chi(F)=4(d-1)$. Moreover, $1/(\theta(F)-1)=\lambda_1(S_{d-1,2d-2})<4d-5$ by~\eqref{eq:Skswindow}.

\subsection{The largest coefficients}\label{sec:largest}

We next determine the largest finite values of $\theta(F)$. For finite families, we use the following result of Mani and Yu.

\begin{lemma}[\cite{MY}]\label{lem:family}
Let $T$ be a complete mixed graph with at least one arc, and let $U_T$ and $A_T$ be as in Theorem~\ref{thm:MY}. Then there is a finite family of mixed graphs whose Tur\'an density coefficient is
\[
\min_{\substack{x\ge 0,\ \one^{\tr}x=1\\ x^{\tr}A_Tx>0}}\frac{1-x^{\tr}U_Tx}{x^{\tr}A_Tx}.
\]
\end{lemma}

As shown in the proof of Proposition~\ref{prop:spectral}, this minimum equals $1+1/\lambda_1(D(T))$. The following proposition shows that such a number need not be the Tur\'an density coefficient of a single mixed graph.

\begin{proposition}\label{prop:golden}
The numbers in $[3/2,\infty)$ that are of the form $\theta(F)$ for a mixed graph $F$ with at least one arc are $3/2$, $1+1/\sqrt2$ and $2$. In particular, the golden ratio $(1+\sqrt5)/2$ is the Tur\'an density coefficient of a finite family of mixed graphs, but not of a single mixed graph.
\end{proposition}

\begin{proof}
A complete graph on $m+2$ vertices with one edge replaced by an arc has coefficient $1+1/m$ by Theorem~\ref{thm:MYfacts}\ref{MY:onearc}; this gives the values $2$ and $3/2$. Theorem~\ref{thm:realization} with $S=P_3$ gives the value $1+1/\sqrt2$, since $\lambda_1(P_3)=\sqrt2$.

Conversely, let $F$ be a mixed graph with at least one arc and $3/2\le\theta(F)<\infty$, and let $T$, $S$ and $r$ be as in Lemma~\ref{lem:order}. Then $\lambda_1(S)=1/(\theta(F)-1)\le2$ and $r\le\lambda_1(S)+3\le5$. If $r=5$, then $\lambda_1(S)=2$ and $\theta(F)=3/2$. Now let $r\le4$. Every connected graph on at most four vertices other than $K_1$, $K_2$, $P_3$, $P_4$, $K_{1,3}$, $K_3$ and $C_4$ contains $K_3$ or $C_4$ as a proper subgraph, so its spectral radius is greater than $2$. Hence, up to isolated vertices, $S$ is one of the graphs $K_2$, $2K_2$, $P_3$, $P_4$, $K_{1,3}$, $K_3$ and $C_4$, whose spectral radii are $1$, $1$, $\sqrt2$, $(1+\sqrt5)/2$, $\sqrt3$, $2$ and $2$, respectively. It therefore suffices to show that $S$ is neither $P_4$ nor $K_{1,3}$.

Suppose that $S$ is $P_4$ or $K_{1,3}$. Then $q(F)\ge r=4$ and $L(F)=\lambda_1(S)<2$. Every tournament $T'$ on three vertices satisfies $\lambda_1(D(T'))=\lambda_1(K_3)=2>L(F)$, so $T'$ is not $F$-admissible, that is, $F\to T'$. We show that $F\to T$, which contradicts $T\in\cT_F$. By Theorem~\ref{thm:MYfacts}\ref{MY:collapsible}, $F$ is collapsible, so $V_{\mathrm t}(F)$ and $V_{\mathrm h}(F)$ are disjoint independent sets.

First suppose that $T$ has two arcs $w\to x$ and $w\to y$ with the same tail. Let $z$ be the fourth vertex of $T$, let $T'$ be the tournament on $\{x,y,z\}$ with arcs $z\to x$, $z\to y$ and $x\to y$, and let $g$ be a homomorphism from $F$ to $T'$. Let $f(v)=w$ if $v\in V_{\mathrm t}(F)$, and let $f(v)=g(v)$ otherwise. If $u\to v$ is an arc of $F$, then $v\notin V_{\mathrm t}(F)$ and $f(v)=g(v)\in\{x,y\}$, so $f(u)\to f(v)$ is one of the arcs $w\to x$ and $w\to y$. If $uv$ is an edge of $F$, then $f(u)\ne f(v)$, because $u$ and $v$ do not both lie in the independent set $V_{\mathrm t}(F)$ and $g(u)\ne g(v)$. Since $T$ is complete, $f$ is a homomorphism from $F$ to $T$. If $T$ has two arcs with the same head, then the same argument applies after reversing all arcs of $F$ and $T$.

It remains to consider the case that no two arcs of $T$ have the same tail or the same head. If $S=K_{1,3}$, then two of the three arcs at its center have the same tail or the same head. Hence $S=P_4$, and the arcs of $T$ form a directed path $v_1\to v_2\to v_3\to v_4$. Let $T'$ be the tournament on $\{v_2,v_3,v_4\}$ with arcs $v_2\to v_3$, $v_3\to v_4$ and $v_4\to v_2$, and let $g$ be a homomorphism from $F$ to $T'$. Let $f(v)=v_1$ if $v\in V_{\mathrm t}(F)$ and $g(v)=v_4$, and let $f(v)=g(v)$ otherwise. Let $u\to v$ be an arc of $F$. Then $v\notin V_{\mathrm t}(F)$, so $f(v)=g(v)$. If $g(u)=v_4$, then $g(v)=v_2$, and $f(u)\to f(v)$ is the arc $v_1\to v_2$. If $g(u)\ne v_4$, then $f(u)\to f(v)$ is the arc $g(u)\to g(v)$, which is $v_2\to v_3$ or $v_3\to v_4$. As before, $f(u)\ne f(v)$ for every edge $uv$ of $F$. Hence $f$ is a homomorphism from $F$ to $T$. This proves the first assertion.

Since $\lambda_1(P_4)=(1+\sqrt5)/2$, we have $1+1/\lambda_1(P_4)=(1+\sqrt5)/2$. This number lies strictly between $3/2$ and $1+1/\sqrt2$, so it is not of the form $\theta(F)$ for a mixed graph $F$ with at least one arc. If $F$ has no arc, then the maximum weight of an $F$-free mixed graph on $n$ vertices is $\rho\,\mathrm{ex}(n,F)$. By the Erd\H{o}s--Stone--Simonovits theorem, $\theta(F)=1+1/(\chi(F)-2)$ if $\chi(F)\ge3$, and $\theta(F)=\infty$ if $F$ is bipartite, so $\theta(F)$ is not the golden ratio. On the other hand, by Lemma~\ref{lem:family} with $D(T)=P_4$, the golden ratio is the coefficient of a finite family of mixed graphs.
\end{proof}

\section{Concluding remarks}\label{sec:remarks}

It would be interesting to determine all Tur\'an density coefficients of single mixed graphs. By Lemma~\ref{lem:order}, every finite value $\theta(F)>1$ is of the form $1+1/\lambda_1(S)$, where $S$ is a graph of some order $r$ with $\lambda_1(S)\ge r-3$. By Theorem~\ref{thm:MYfacts}\ref{MY:onearc}, this number is attained if $\lambda_1(S)$ is an integer, and by Theorem~\ref{thm:realization}, it is attained if $r-2<\lambda_1(S)<r-1$. Hence only the range $r-3<\lambda_1(S)<r-2$ remains. By Proposition~\ref{prop:golden}, this range contains no new coefficients if $r\le4$. For $r\ge5$, we do not know which numbers in this range are attained. In this range, $\chi(F)=r-1$ by Lemma~\ref{lem:order}, whereas the complete mixed graph $T_S$ constructed from $S$ as in Section~\ref{sec:construction} has $r$ vertices. Therefore Lemma~\ref{lem:rigidity} cannot be applied to homomorphisms from $F$ to $T_S$, and a new argument is needed.

\section*{Acknowledgements}

This research was supported by the National Natural
Science Foundation of China (Grant No.~12331012)

\section*{Declaration on the use of generative AI}
AI tools were used to improve the language and organization of the manuscript, assist in checking mathematical results, and simplify proofs. The authors take full responsibility for the content and mathematical correctness of the manuscript.

\end{document}